\documentclass[11pt,a4paper]{article}

\usepackage[T1]{fontenc}
\usepackage[utf8]{inputenc}
\usepackage{lmodern}
\usepackage{microtype}
\usepackage{amsmath,amssymb,amsthm,mathtools,mathrsfs}
\usepackage{booktabs}
\usepackage{enumitem}
\usepackage{geometry}
\usepackage[colorlinks=true,linkcolor=blue,citecolor=blue,urlcolor=blue]{hyperref}
\newcommand{\address}[2][]{%
  \par\bigskip
  \noindent\textsc{#2}\par}

\newcommand{\email}[1]{%
  \par\smallskip
  \noindent\textit{E-mail address: }
  \href{mailto:#1}{\texttt{#1}}\par}

\setlist{itemsep=2pt,topsep=4pt}

\newtheorem{theorem}{Theorem}[section]
\newtheorem{proposition}[theorem]{Proposition}

\theoremstyle{definition}
\newtheorem{definition}[theorem]{Definition}

\newtheorem{question}[theorem]{Question}
\theoremstyle{remark}
\newtheorem{remark}[theorem]{Remark}

\newcommand{\PP}{\mathbb P}

\newcommand{\Gr}{\operatorname{Gr}}
\newcommand{\Sing}{\operatorname{Sing}}
\newcommand{\Tr}{\operatorname{Tr}}

\newcommand{\cK}{\mathcal K}
\newcommand{\cL}{\mathcal L}
\newcommand{\cP}{\mathcal P}
\newcommand{\cS}{\mathcal S}
\newcommand{\cT}{\mathcal T}
\newcommand{\subjclass}[2][2020]{%
  \par\smallskip
  \noindent{\small\textbf{#1 Mathematics Subject Classification:}
  #2\par}}

\newcommand{\keywords}[1]{%
  \par\smallskip
  \noindent{\small\textbf{Keywords:} #1\par}}
\title{Secant spreads and transversal closures:\\
point--line operators beyond the plane}

\author{Justyna Szpond}
\date{}

\begin{document}

\maketitle

\begin{abstract}
Roulleau's point--line operators provide a systematic way to construct and
iterate finite incidence configurations in the projective plane.  We propose a
higher-dimensional extension of this point of view.  The direct analogue takes
the prescribed rich secants of a finite set and then the prescribed multiple
intersection points of those secants.  In $\PP^3$, however, most pairs of lines
are skew.  This makes it natural to refine the construction by choosing a
secant spread and by studying residual secants, common transversals, and their
trace points.  The Klein quadric gives an efficient intrinsic description of
the transversal operation.

We introduce secant-intersection, spread-completion, and transversal-closure
operations and illustrate them on symmetric geproci configurations.  A
coordinate computation shows that a bisecant spread of the $D_4$ configuration
canonically completes it to the $F_4$ configuration.  Further exact
computations recover the Klein configuration from the four-secants of $F_4$
and produce a $(12,12)$-grid from the exceptional five-secant spreads of the
$H_4$ configuration.  These examples suggest a spread-refined incidence
dynamics in which an operation may enlarge a configuration, reconstruct it,
or lead to a structured non-geproci near-miss.
\end{abstract}


\bigskip

\section{Introduction}

Let $P$ be a finite point configuration in the projective plane.  Two of the
most elementary operations in incidence geometry are to form the lines
containing a prescribed number of points of $P$, and then to form the multiple
intersection points of the resulting line arrangement.  Roulleau placed these
constructions in an operator-theoretic framework and studied fixed,
extinguishing, periodic, and divergent arrangements
\cite{RoulleauOperators,RoulleauDynamics}.  The same operators have already
proved useful for constructing new free curve arrangements
\cite{PokoraRoulleau}.

The purpose of this note is to begin a corresponding theory for finite point
sets in $\PP^N$, with particular emphasis on $\PP^3$.  The direct extension of
Roulleau's operators is immediate: take rich lines and then their multiple
intersection points.  The geometry changes substantially in dimension three,
because two lines need not meet.  This apparent obstruction contains useful
information.  Rich secants can form partial spreads, and distinguished
subfamilies of a spread can admit common transversals.  Both phenomena are
invisible in the plane.

Our main objects are therefore not only the rich secant arrangement of a point
set $Z$, but also:
\begin{itemize}
\item the skewness graph of its rich secants;
\item exact covers of $Z$ by pairwise skew secants;
\item intersections of the residual secants relative to such a cover;
\item the common-transversal schemes of selected subfamilies;
\item the trace points cut out by the transversals on the spread lines.
\end{itemize}
The terminology and the notation $\cL$, $\cP$, and $\Psi$ are deliberately
chosen to agree with Roulleau's notation in the planar case.  We do not,
however, import the full formalism of the ring of line operators.  A choice of
spread is extra geometric data, and the resulting construction is usually a
multi-valued correspondence rather than the iteration of a single operator.

Our first motivation comes from geproci sets.  Recall that a finite set
$Z\subset\PP^3$ is $(a,b)$-geproci if its projection from a general point to a
plane is a complete intersection of curves of degrees $a$ and $b$.  The
systematic study of such sets was initiated in \cite{ChiantiniMigliore}; see
\cite{ConfigurationsProjections,SkewLines} for many examples and the broader
context.  The configurations attached to the root systems $D_4$, $F_4$, and
$H_4$, as well as the Klein and Penrose configurations, have exceptionally rich
secant geometry.  Their spreads and transversals reveal relations that are not
visible from their projected complete intersections alone.

The paper is organized as follows.  In Section~\ref{sec:operators} we extend
Roulleau's point operators to $\PP^N$.  Sections~\ref{sec:spreads} and
\ref{sec:transversals} introduce spread-refined and transversal closures.  In
Section~\ref{sec:geproci} we explain the connection with the geproci problem.
Sections~\ref{sec:D4}, \ref{sec:F4}, and \ref{sec:H4} give the first
applications.  We conclude with further computational evidence and a concrete
research program.

Throughout, $k$ is a field and all finite point sets are reduced.  The general
definitions work over an arbitrary field.  The examples involving $F_4$ and
$H_4$ are considered in characteristic zero, over fields containing the
coordinates in question.

\section{From planar point--line operators to secant operators}
\label{sec:operators}

Let $M,R\subseteq\{2,3,\ldots\}$.  If $Z\subset\PP^N$ is finite, define
\begin{equation}\label{eq:rich-lines}
\cL_M^{(N)}(Z)
=
\left\{
L\in\Gr(1,N): |L\cap Z|\in M
\right\}.
\end{equation}
If $\mathscr L$ is a finite family of lines in $\PP^N$, define
\begin{equation}\label{eq:multiple-points}
\cP_R^{(N)}(\mathscr L)
=
\left\{
Q\in\PP^N:
\#\{L\in\mathscr L:Q\in L\}\in R
\right\}.
\end{equation}
We use the abbreviations $\cL_r=\cL_{\{r\}}$,
$\cL_{\geq r}=\cL_{\{r,r+1,\ldots\}}$, and similarly for $\cP$.

\begin{definition}[Higher-dimensional point operator]
The $(M,R)$-secant point operator on finite subsets of $\PP^N$ is
$$
\Psi_{M,R}^{(N)}(Z)
=
\cP_R^{(N)}\bigl(\cL_M^{(N)}(Z)\bigr).
$$
\end{definition}

For $N=2$, this is exactly Roulleau's point operator $\Psi_{M,R}$
\cite[Section~2.2]{RoulleauOperators}.  Roulleau also defines the line
operator
$$
\Lambda_{M,R}(\mathscr L)
=
\cL_R^{(2)}\bigl(\cP_M^{(2)}(\mathscr L)\bigr),
$$
and planar duality exchanges $\Lambda$ and $\Psi$.  In $\PP^N$ for $N\geq3$,
points are dual to hyperplanes rather than lines, so there is no equally direct
point--line symmetry.  The operator $\Psi_{M,R}^{(N)}$ nevertheless remains
natural.

There is also a useful algebro-geometric interpretation.  Let
$$
\Sigma_M(Z)
=
\left(\bigcup_{L\in\cL_M^{(N)}(Z)}L\right)_{\mathrm{red}}
$$
be the reduced union of the prescribed secants.

\begin{proposition}\label{prop:singular-secants}
Set-theoretically,
$$
\Sing\bigl(\Sigma_M(Z)\bigr)_{\mathrm{red}}
=
\Psi_{M,\geq2}^{(N)}(Z).
$$
Consequently, the new singular points of the secant union are
$$
\Sing\bigl(\Sigma_M(Z)\bigr)_{\mathrm{red}}\setminus Z
=
\Psi_{M,\geq2}^{(N)}(Z)\setminus Z.
$$
\end{proposition}

\begin{proof}
Away from the intersections of distinct components, the reduced union is
locally a single line and is smooth.  At a point lying on at least two distinct
line components, the reduced union has at least two branches and is singular.
\end{proof}

For a single integer $r\geq2$, we write
$$
N_r(Z)
=
\Psi_{\{r\},\geq2}^{(N)}(Z)\setminus Z
$$
and call this the pure $r$-secant intersection layer.  It is often useful to
remember the incidence multiplicity
$$
\mu_r(Q)
=
\#\{L\in\cL_r^{(N)}(Z):Q\in L\},
\qquad Q\in N_r(Z).
$$

\begin{remark}
Proposition~\ref{prop:singular-secants} shows that the first part of the present
program is literally a higher-dimensional version of Roulleau's construction.
The new feature begins when one records which secants are skew and selects
special subfamilies before applying the intersection operator.
\end{remark}

\section{Secant spreads and spread-refined closure}
\label{sec:spreads}

\begin{definition}[Secant spread]
A partial spread in $\PP^3$ is a finite family of pairwise skew lines.  A
secant spread of a finite set $Z\subset\PP^3$ is a partial spread $\cS$ of
secants satisfying
$$
Z\subseteq\bigcup_{L\in\cS}L.
$$
It is uniform of weight $r$ if $\cS\subseteq\cL_r^{(3)}(Z)$.
\end{definition}

Because the lines of a partial spread are pairwise disjoint, every point of
$Z$ lies on a unique member of a secant spread.  Thus, for a uniform spread,
$$
|Z|=r|\cS|.
$$
This is the numerical pattern of a half grid, but it does not by itself imply
the geproci property.

The skewness graph of a finite line family $\mathscr L$ has vertex set
$\mathscr L$, with two vertices joined when the corresponding lines are skew.
Partial spreads are cliques in this graph, and secant spreads are cliques
satisfying an exact-cover condition on $Z$.  This converts the enumeration of
spreads into a finite combinatorial problem.

Let $\cS\subseteq\cL_r^{(3)}(Z)$ be a uniform spread and set
$$
\mathscr R_r(Z;\cS)
=
\cL_r^{(3)}(Z)\setminus\cS.
$$

\begin{definition}[Residual spread completion]
The residual intersection layer and the residual spread completion are
$$
N_r(Z;\cS)
=
\cP_{\geq2}^{(3)}\bigl(\mathscr R_r(Z;\cS)\bigr)\setminus Z
$$
and
$$
\operatorname{SpCl}_r(Z;\cS)
=
Z\cup N_r(Z;\cS),
$$
respectively.
\end{definition}

The points of the full intersection layer can also be divided according to
their position relative to the chosen spread:
$$
B_{\cS,r}
=
N_r(Z)\cap\bigcup_{L\in\cS}L,
\qquad
H_{\cS,r}
=
N_r(Z)\setminus B_{\cS,r}.
$$
We call these the covered part and the hole part.  The terminology is borrowed
from finite geometry, where holes are points not covered by a partial spread.
Here the finite set $N_r(Z)$ plays the role of the relevant finite universe.

The operation $\operatorname{SpCl}_r$ is choice-dependent.  It is therefore
better regarded as a correspondence
$$
Z
\dashrightarrow
\left\{
\operatorname{SpCl}_r(Z;\cS):
\cS\text{ is an }r\text{-secant spread of }Z
\right\}.
$$
If the automorphism group of $Z$ acts transitively on the spreads, the output
may still be canonical up to projective equivalence.

\section{Transversal closure and the Klein quadric}
\label{sec:transversals}

Let $V$ be a four-dimensional vector space.  The Grassmannian of lines in
$\PP(V)$ is embedded by Pl\"ucker coordinates as the Klein quadric
$$
\cK
=
\Gr(2,V)
\subset
\PP(\textstyle\bigwedge^2 V)
\simeq\PP^5.
$$
The quadratic form defining $\cK$ induces a polarity on $\PP^5$.  If $L$ and
$M$ are lines in $\PP^3$, then
$$
L\cap M\neq\varnothing
\quad\Longleftrightarrow\quad
\kappa(L)\perp\kappa(M),
$$
where $\kappa$ denotes the Klein embedding.

For a finite family $\mathscr A$ of lines, let $W_{\mathscr A}$ be the vector
span of Pl\"ucker representatives of its members.

\begin{definition}[Transversal scheme]
The common-transversal scheme of $\mathscr A$ is
$$
\cT(\mathscr A)
=
\cK\cap\PP\bigl(W_{\mathscr A}^{\perp}\bigr).
$$
Its closed points correspond to the lines meeting every member of
$\mathscr A$.
\end{definition}

\begin{proposition}\label{prop:transversal-dimension}
Suppose that the projective span of the Klein points of $\mathscr A$ has
dimension $d$.  Then its polar space has projective dimension $4-d$, and
$$
\cT(\mathscr A)
=
\cK\cap\PP^{,4-d}.
$$
In particular:
\begin{enumerate}[label=\textup{(\roman*)}]
\item if $d=2$, a proper intersection is a plane conic, as in the regulus
case;
\item if $d=3$, a proper intersection is a zero-dimensional scheme of degree
two;
\item if $d=4$, there is at most one common transversal;
\item if $d=5$, there is no common transversal.
\end{enumerate}
\end{proposition}

\begin{proof}
The assertions follow from the Klein polarity and from intersecting the quadric
$\cK\subset\PP^5$ with the indicated polar linear space.
\end{proof}

The case $d=3$ is especially useful: unless the polar line is tangent to or
contained in $\cK$, the family has exactly two common transversals.

\begin{definition}[Transversal trace and closure]
Assume that $\cT(\mathscr A)$ is finite and that no member of
$\cT(\mathscr A)$ belongs to $\mathscr A$.  Define
$$
\Tr(\mathscr A)
=
\{L\cap T:L\in\mathscr A,\ T\in\cT(\mathscr A)\}.
$$
If $Z$ is supported on the lines of $\mathscr A$, its transversal closure
along $\mathscr A$ is
$$
\operatorname{TrCl}(Z;\mathscr A)
=
Z\cup\Tr(\mathscr A).
$$
\end{definition}

A complete spread may have no common transversal, while special proper
subfamilies have two.  We therefore also use the maximal finite
partial-transversal closure: one takes the traces of maximal subfamilies whose
transversal schemes are finite and nonempty.  This refinement is essential for
the Penrose and Klein configurations discussed below.

\section{Why geproci configurations are a natural testing ground}
\label{sec:geproci}

\begin{definition}
Let $2\leq a\leq b$.  A finite set $Z\subset\PP^3$ of $ab$ points is
$(a,b)$-geproci if, for a general center $P\in\PP^3$, the image of $Z$ under
the projection $\pi_P:\PP^3\dashrightarrow\PP^2$ is a complete intersection
of plane curves of degrees $a$ and $b$.
\end{definition}

Suppose that $Z$ has a uniform spread of $b$ lines of weight $a$.  After a
general projection, the union of the images of the spread lines is a plane
curve of degree $b$ containing $\pi_P(Z)$.  Thus one half of the desired
complete intersection is already present.  The difficult question is whether
there is a second curve of degree $a$ meeting it exactly in the projected
points.  This explains why spread geometry is naturally related to the
geproci problem, but also why the existence of a spread alone is not enough.

Our extension program applies the operations of Sections~\ref{sec:spreads}
and \ref{sec:transversals} to a known geproci set $Z$ and then tests whether a
natural output $Z'$ remains geproci.  There are at least three possible
outcomes:
\begin{enumerate}
\item $Z'$ is a larger geproci configuration;
\item the construction returns $Z$ or reconstructs it from an associated
grid;
\item $Z'$ has striking incidence geometry but fails the projected complete
intersection test.
\end{enumerate}
The third outcome is mathematically useful: it separates incidence symmetry
from the more rigid interpolation property encoded by general projection.

\section[A spread completion from D4 to F4]{A spread completion from $D_4$ to $F_4$}
\label{sec:D4}

Let $e_1,\ldots,e_4$ be the standard basis of $k^4$, and assume
$\operatorname{char}(k)\neq2$.  Put
$$
p_{ij}^{\pm}=[e_i\pm e_j],
\qquad 1\leq i<j\leq4,
$$
and let
$$
D_4=\{p_{ij}^{\pm}:1\leq i<j\leq4\}\subset\PP^3.
$$
This is the projectivized $D_4$ root configuration.  It consists of twelve
points, is $(3,4)$-geproci, and has eighteen pure bisecants
\cite{ConfigurationsProjections}.

Consider the following six bisecants:
\begin{align*}
L_1&=\langle p_{12}^{+},p_{12}^{-}\rangle,&
L_2&=\langle p_{13}^{+},p_{24}^{+}\rangle,\\
L_3&=\langle p_{13}^{-},p_{24}^{-}\rangle,&
L_4&=\langle p_{14}^{+},p_{23}^{-}\rangle,\\
L_5&=\langle p_{14}^{-},p_{23}^{+}\rangle,&
L_6&=\langle p_{34}^{+},p_{34}^{-}\rangle.
\end{align*}

\begin{theorem}[Bisecant spread completion]\label{thm:D4-F4}
The family $\cS=\{L_1,\ldots,L_6\}$ is a bisecant spread of $D_4$.
The pairwise intersections outside $D_4$ of the remaining twelve bisecants
form the set
$$
D_4'
=
\{[e_1],[e_2],[e_3],[e_4]\}
\cup
\bigl\{[1:\varepsilon_2:\varepsilon_3:\varepsilon_4]:
\varepsilon_i\in\{\pm1\}\bigr\}.
$$
In particular, $|D_4'|=12$, the set $D_4'$ is projectively equivalent to
$D_4$, and
$$
\operatorname{SpCl}_2(D_4;\cS)
=
D_4\cup D_4'
=
F_4,
$$
where the last set is the projectivized $F_4$ root configuration.
Moreover, every line of $\cS$ contains two points of $D_4$ and two points of
$D_4'$.
\end{theorem}

\begin{proof}
The six displayed lines cover the twelve points of $D_4$.  Computing their
Pl\"ucker coordinates shows that no two meet, so $\cS$ is a spread.

There are $\binom{12}{2}=66$ pairs of $D_4$ points.  Grouping the pairs that
span the same line gives sixteen trisecants and eighteen pure bisecants.  After
removing the six members of $\cS$, a direct solution of the $\binom{12}{2}$
line-intersection systems for the residual family gives precisely the four
coordinate points and the eight sign points displayed above.  No further
intersection lies outside $D_4$.

The linear transformation
$$
A=
\begin{pmatrix}
1&1&0&0\\
1&-1&0&0\\
0&0&1&1\\
0&0&1&-1
\end{pmatrix}
$$
sends the projective points $[e_i\pm e_j]$ onto the four coordinate points
and the eight sign points.  Hence $A(D_4)=D_4'$.  Finally, the long roots of
$F_4$ projectivize to $D_4$, while its short roots projectivize to $D_4'$.
Substitution in the six equations of the spread lines gives the last
incidence assertion.
\end{proof}

The $F_4$ configuration is $(4,6)$-geproci
\cite{ChiantiniMigliore,ConfigurationsProjections}.  Thus
Theorem~\ref{thm:D4-F4} gives a first instance in which a spread-refined
incidence operation takes one geproci set to a strictly larger one.

\begin{remark}
The same spread has two common transversals.  Their traces form a
$(2,6)$-grid.  Adjoining one or both trace rows gives natural configurations
of $18$ and $24$ points, but these extensions are not geproci.  Already for
$D_4$, residual intersection and transversal closure therefore define two
geometrically different branches.
\end{remark}

\section[Transversal completion of F4]{Transversal completion of $F_4$}
\label{sec:F4}

The configuration $F_4$ has twenty-four points.  Its eighteen four-secants
form the incidence structure $(24_3,18_4)$: every point lies on three of the
lines and every line contains four points.  Two of these lines are either
skew or meet at an $F_4$ point.  They admit six spreads of six lines, arranged
in two resolutions of the eighteen-line family.

Each four-secant carries a harmonic quadruple.  After a projective coordinate
on the line is chosen, its four $F_4$ points are
$$
\{\infty,0,1,-1\}\subset\PP^1.
$$
There is a distinguished additional pair $\{i,-i\}$, completing the harmonic
quadruple to the octahedral six-point set
$$
\{\infty,0,1,-1,i,-i\}.
$$

\begin{proposition}[Exact coordinate computation]\label{prop:F4-Klein}
For each four-secant spread $\cS$ of $F_4$, the six Klein points
$\kappa(L)$, $L\in\cS$, span a $\PP^3$.  The polar line meets the Klein
quadric in two reduced points, so $\cS$ has exactly two common transversals.
The traces obtained from all six spreads consist of thirty-six new points,
and
$$
F_4\cup\bigcup_{\cS}\Tr(\cS)
$$
is projectively equivalent to the Klein configuration $K_{60}$.
\end{proposition}

\begin{proof}
Work with the root coordinates of Theorem~\ref{thm:D4-F4}.  Enumerating the
four-secants and their exact covers gives six spreads.  For each spread, the
$6\times6$ matrix of Pl\"ucker coordinates has rank four.  Its polar line
meets the Klein quadric in a reduced degree-two scheme.  The two corresponding
transversals cut on each spread line the pair completing the harmonic
quadruple to the octahedral six-point set.

Every four-secant belongs to two spreads, and the same pair is recovered from
both.  Hence there are $18\cdot2=36$ new points.  The resulting thirty
six-point lines and sixty points form the incidence structure $(60_3,30_6)$.
An exact projective coordinate comparison over $\mathbb Q(i)$ identifies this
set with the standard Klein configuration of \cite{KleinConfiguration}.
\end{proof}

Thus the passage
$$
F_4\longmapsto K_{60}
$$
can be read in two equivalent ways: it is the transversal closure of the six
four-secant spreads, or the simultaneous linewise octahedral completion of the
eighteen harmonic quadruples.

\begin{remark}[Computational certificate]
Proposition~\ref{prop:F4-Klein} uses exact arithmetic, not numerical
recognition.  A compact reproducibility certificate consists of the list of
the eighteen four-secants, the six exact covers, the six polar lines in
Pl\"ucker space, and one projective matrix identifying the resulting point set
with standard coordinates for $K_{60}$.
\end{remark}

\section[The exceptional spreads of H4]{The exceptional spreads of $H_4$}
\label{sec:H4}

Let $H_{4,60}\subset\PP^3$ be the projectivization of the $H_4$ root system.
It is a $(6,10)$-geproci set which is not a half grid
\cite{H4Projections}.  Its rich-line distribution begins with seventy-two
five-secants, two hundred pure trisecants, and four hundred fifty pure
bisecants.  The five-secants are closed under intersections.

Exact computations over $\mathbb Q(\sqrt5)$ show that the seventy-two
five-secants admit eighty-four spreads of twelve lines.  The spreads separate
into two classes according to their Pl\"ucker spans: seventy-two have no common
transversal, while twelve have exactly two.

\begin{proposition}[Computer-assisted]\label{prop:H4-grid}
The twenty-four transversal lines arising from the twelve exceptional
five-secant spreads of $H_{4,60}$ split into two families
$$
\mathscr A=\{A_1,\ldots,A_{12}\},
\qquad
\mathscr B=\{B_1,\ldots,B_{12}\}
$$
such that the lines within each family are pairwise skew and every $A_i$ meets
every $B_j$.  Consequently,
$$
\cT_{144}
=
\{A_i\cap B_j:1\leq i,j\leq12\}
$$
is a $(12,12)$-grid and hence a $(12,12)$-geproci set.
\end{proposition}

\begin{proof}
Starting from the standard $H_4$ coordinates, enumerate all five-secants and
all twelve-line exact covers.  For each cover, compute the span of its
Pl\"ucker points and its polar section of the Klein quadric.  Exactly twelve
polar sections are reduced schemes of degree two.  The resulting twenty-four
lines have a skewness graph with two complete components of size twelve, and
the incidence matrix between the components is the $12\times12$ all-one
matrix.  The $144$ intersections are distinct.  Two opposite rulings of a
smooth quadric give a grid, and the geproci assertion follows from the standard
projection argument for grids.
\end{proof}

The construction therefore sends a non-grid geproci configuration to a grid:
$$
H_{4,60}\longmapsto\cT_{144}.
$$
The union $H_{4,60}\cup\cT_{144}$ is not geproci.  For a single exceptional
spread, adjoining its twenty-four trace points also fails: the unique octic in
a general projection is the product of the projected $H_4$ sextic and the two
projected transversal lines.  This provides a concrete example in which the
trace layer is geproci but its union with the initial configuration is not.

There is a converse description.  On every line of either ruling of
$\cT_{144}$, the twelve grid points form the icosahedral orbit on $\PP^1$,
projectively equivalent to the zero set of Klein's binary form
$$
XY\bigl(X^{10}+11X^5Y^5-Y^{10}\bigr).
$$
The antipodal pairing of these twelve points defines thirty-six marked
$2\times2$ rectangles on the grid.  The two diagonals of every rectangle give
the seventy-two five-secants of $H_{4,60}$; their off-quadric intersections
recover the original sixty points.  Thus the construction is reversible after
the icosahedral marking is remembered.

\section{Further examples and an incidence dynamics}
\label{sec:further}

The preceding examples are part of a larger pattern suggested by exact
experiments.  Table~\ref{tab:experiments} records the most relevant data.  The
last two rows are included as a guide for further work; their final versions
should be accompanied by number-field certificates and the exact scripts used
for projective identification.

\begin{table}[ht]
\centering
\small
\begin{tabular}{@{}lllll@{}}
\toprule
input & selected lines & spreads & exceptional behavior & output \\
\midrule
$D_4$ & $18$ bisecants & $6$ of size $6$ & residual intersections
& $F_4$ \\
$F_4$ & $18$ four-secants & $6$ of size $6$ & two transversals
& $K_{60}$ \\
$K_{60}$ & $30$ six-secants & $6$ of size $10$ & partial closure
& $K_{60}$ \\
$H_{4,60}$ & $72$ five-secants & $84$ of size $12$ & $12$ with two transversals
& $(12,12)$-grid \\
Penrose $P_{40}$ & $90$ four-secants & $459$ of size $10$ & $27$ exceptional
& $K_{60}$ \\
$Z_{120}$ & $80$ six-secants & $48$ of size $20$ & $4$ with two transversals
& $(8,20)$-grid \\
\bottomrule
\end{tabular}
\caption{Spread-refined constructions in the symmetric examples.}
\label{tab:experiments}
\end{table}

For the Klein configuration, a complete six-secant spread has no common
transversal: its ten Pl\"ucker points span $\PP^5$.  Nevertheless, maximal
subfamilies with finite transversal schemes reconstruct the other Klein lines.
All trace points are old points, so $K_{60}$ behaves as a fixed point of the
maximal finite partial-transversal closure.

For the Penrose configuration, an exceptional four-secant spread has a
canonical partition into five pairs.  Every union of three pairs has two common
transversals.  The twenty lines obtained in this way, together with the ten
spread lines, support sixty trace points forming $K_{60}$.  On each spread line
the operation enlarges an equianharmonic four-point set with tetrahedral
symmetry to an octahedral six-point set.

For the $120$-point configuration, the transversals of the four exceptional
six-secant spreads yield a marked $(8,20)$-grid.  Its factors are projectively
the vertex sets of a cube and a dodecahedron.  Taking the diagonals of the
antipodal $2\times2$ rectangles recovers the distinguished six-secants and the
original $120$ points.

These constructions resemble Roulleau's dynamics, but the correct object is a
directed graph or groupoid of configurations rather than a single orbit.  A
vertex records a point configuration, possibly together with a marked spread;
an arrow records residual intersection, transversal closure, or diagonal
reconstruction.  In this language:
\begin{itemize}
\item $D_4\to F_4\to K_{60}$ is an enlarging branch;
\item $K_{60}$ is a partial-transversal fixed point;
\item $H_{4,60}\leftrightarrow\cT_{144}$ is a two-way correspondence after
the grid is marked;
\item many bisecant or trisecant branches terminate in structured
non-geproci configurations.
\end{itemize}

\section{A computational and theoretical program}
\label{sec:program}

The experiments above lead to the following reproducible procedure for a
finite configuration $Z\subset\PP^3$.
\begin{enumerate}
\item Enumerate $\cL_r(Z)$ for all relevant weights $r$ by grouping pairs of
points with the same Pl\"ucker coordinates.
\item Construct the skewness graph.  Enumerate maximal cliques and exact covers
of $Z$, and quotient the resulting spreads by $\operatorname{Aut}(Z)$.
\item For every spread and every geometrically distinguished subfamily,
compute the Pl\"ucker span and the scheme
$\cK\cap\PP(W_{\mathscr A}^{\perp})$.
\item Compute residual intersection layers, transversal traces, covered parts,
and hole parts, retaining the incidence multiplicities and group orbits.
\item For every natural extension, compute the line distribution and the
Hilbert function of a general projection.  When a low-degree equation occurs,
determine whether it has a forced reducible component.
\item When a trace layer is a grid, determine the projective equivalence
classes of the two marked point sets on $\PP^1$, then search for canonical
pairings and diagonal reconstructions.
\end{enumerate}

This program separates finite incidence computations from interpolation tests.
The former are exact over the field of definition.  For the latter, a single
special projection can disprove the expected maximal rank only in the
appropriate semicontinuity direction; positive geproci assertions require
either a conceptual argument or a certificate valid on a nonempty open set of
projection centers.

The following questions appear particularly natural.

\begin{question}
For which finite configurations $Z\subset\PP^3$ is the set of spread-refined
outputs finite up to projective equivalence?  When does it contain a fixed or a
periodic configuration in the sense suggested above?
\end{question}

\begin{question}
Is there a numerical, homological, or representation-theoretic criterion that
distinguishes spreads whose transversal traces are geproci from those producing
only reducible projected equations or generic Hilbert functions?
\end{question}

\begin{question}
Under what hypotheses does a symmetric secant spread induce a finite subgroup
of $\operatorname{PGL}_2$ on a typical spread line?  Do the exceptional finite
subgroups $A_4$, $S_4$, and $A_5$ account for the tetrahedral, octahedral, and
icosahedral markings occurring in the known characteristic-zero examples?
\end{question}

\begin{question}
Can every sufficiently symmetric non-grid geproci configuration in
characteristic zero be reached from a marked grid by a finite sequence of
diagonal reconstructions and transversal closures?
\end{question}

\section{Concluding remarks}

Roulleau's operator language captures the first step of the construction
exactly: select rich lines and then select their multiple intersection points.
In dimension three, skewness forces a refinement.  A spread remembers which
secants form an exact disjoint cover, the Klein quadric controls their common
transversals, and trace points create new configurations on the same lines.

The examples show that this additional structure is not decorative.
Residual bisecant intersections complete $D_4$ to $F_4$; four-secant
transversals complete $F_4$ to the Klein configuration; exceptional
five-secant spreads of $H_4$ produce an icosahedrally marked grid.  At the same
time, many equally symmetric branches fail to preserve geprociness.  The
spread-refined operator viewpoint therefore offers both a construction method
and a mechanism for distinguishing incidence symmetry from the geometry of
general projection.

\address[J.~Szpond]{Department of Mathematics,
University of the National Education Commission, Krakow,
Podcho\-r\c a\.zych~2,
PL-30-084 Krak\'ow, Poland}

\email{szpond@gmail.com}

\end{document}